\documentclass[11pt,a4paper]{article}
\usepackage[T1]{fontenc}
\usepackage{lmodern}
\usepackage{amsmath,amssymb,amsthm}
\usepackage[hmargin=19mm,top=23mm,bottom=25mm]{geometry}
\usepackage[bottom]{footmisc}
\usepackage[hidelinks,hyperfootnotes=false]{hyperref}
\hypersetup{pdftitle={Scott sobriety of locally compact dcpos: A counterexample and a sufficient condition}}
\newtheorem{theorem}{Theorem}[section]
\newtheorem{lemma}[theorem]{Lemma}
\newtheorem{proposition}[theorem]{Proposition}
\newtheorem{corollary}[theorem]{Corollary}
\newtheorem{problem}[theorem]{Problem}
\newcommand{\N}{\mathbb N}
\newcommand{\Q}{\mathbb Q}
\newcommand{\up}{\mathord{\uparrow}}
\newcommand{\dn}{\mathord{\downarrow}}
\newcommand{\HH}{\mathcal H}
\newcommand{\GG}{\mathcal G}
\newcommand{\KK}{\mathcal K}
\newcommand{\II}{\mathcal I}
\newcommand{\OO}{\mathcal O}
\newcommand{\Fin}[1]{[#1]^{<\omega}}
\newcommand{\Tr}{\operatorname{Tr}}
\newcommand{\cl}{\operatorname{cl}}

\newcommand{\numid}[1]{\eqno\hbox{\refstepcounter{equation}\label{#1}(\theequation)}}
\makeatletter
\renewcommand{\@seccntformat}[1]{\csname the#1\endcsname.\enspace}
\renewcommand{\section}{\@startsection{section}{1}{\z@}
  {-3ex \@plus -0.7ex \@minus -0.2ex}{1.4ex \@plus 0.2ex}
  {\normalfont\normalsize\bfseries}}
\renewcommand{\subsection}{\@startsection{subsection}{2}{\z@}
  {-2.2ex \@plus -0.5ex \@minus -0.2ex}{0.8ex \@plus 0.2ex}
  {\normalfont\normalsize\itshape}}
\newcommand{\PaperFirstPageNotes}{%
  \begingroup
    \renewcommand{\thefootnote}{}%
    \long\def\@makefntext##1{\noindent##1}%
    \footnotetext{%
  
      \noindent This work is supported by the National Natural Science Foundation of China (Grant nos.12471438,12601906) and the Sichuan Science and Technology Program (Grant No. 2026NSFSC0784).\par
      \noindent\textit{E-mail:}\enspace
        hezhengmaomath@163.com (Zhengmao He).}%
  \endgroup}
\makeatother
\begin{document}
\thispagestyle{empty}
\begin{center}
{\LARGE A locally compact dcpo is not Scott sober\par}
\smallskip
\bigskip
{\large Zhengmao He\par}
\smallskip
{\small\itshape
School of Sciences, Southwest Petroleum University,Chengdu 610500, Sichuan China\par}

\end{center}
\PaperFirstPageNotes
\bigskip
\hrule
\vspace{0.55\baselineskip}
\noindent\textbf{Abstract}\par\smallskip
\noindent
We consider the question of Xu and Zhao concerning the sobriety of a
locally compact dcpo with respect to the Scott topology. We obtain the
following two results.\par
\noindent\hspace*{\parindent}(1) There exists a dcpo $P$ such that $\Sigma P$
is locally compact and $P$ is an irreducible Scott closed set without a greatest
element. Thus $\Sigma P$ is non-sober, giving a negative answer to the question of Xu and Zhao.\par
\noindent\hspace*{\parindent}(2) Let $L$ be a locally compact dcpo.
If for each nonempty Scott closed set $A\subseteq L$ and each nonempty
$U\in\sigma(A)$ there exists an at most countable $S\subseteq U$ with
$\operatorname{int}_A(\up_A S)\ne\varnothing$, then $\Sigma L$ is sober.\par

\smallskip


\par
\vspace{0.55\baselineskip}
\hrule

\section{Introduction}

Sobriety of a Scott space asks whether every irreducible Scott closed set has a
greatest element. A basic question in domain theory is which properties of a dcpo
ensure this condition.
Continuous dcpos, including the continuous lattices introduced by Scott
\cite{Scott}, are Scott sober by approximation with respect to the
way-below relation \cite{CLD,Lawson}. Gierz, Lawson and Stralka obtained
the corresponding result for quasicontinuous dcpos using finite
approximating sets \cite{CLD,GLS}. For an arbitrary dcpo, an irreducible Scott closed set need not have a
greatest element. In 1981, Johnstone gave a countable dcpo for which
the whole Scott space is such a closed set \cite{Johnstone}. Isbell
then constructed a complete lattice whose Scott topology is non-sober
\cite{Isbell}. Xu, Xi and Zhao obtained a complete Heyting algebra with
this property \cite{XXZ} and Miao, Xi, Li and Zhao obtained a countable
distributive complete lattice \cite{MXLZ}. More recently, Xi, Shen and
Zhao proved that for a second countable $T_3$ space $X$, the regular
open algebra of $X$ is Scott sober if and only if the isolated points
are dense in $X$. In particular, the Scott space of the regular open
algebra of the real line is non-sober \cite{XSZ}.

Local compactness enters the study of sobriety through the open set
lattice. By the representation theorem of Hofmann and Lawson,
distributive continuous lattices have locally compact sober spectra
\cite{HL}. For a sober space $X$, local compactness of $X$ is equivalent
to continuity of its open set lattice \cite{HL,GL}. Moreover, the
Hofmann--Mislove theorem gives a correspondence between the nonempty
compact saturated subsets of $X$ and the proper Scott open filters of
its open set lattice \cite{HM}. In the case of a locally compact dcpo,
Kou proved that Scott sobriety is equivalent to well-filteredness
\cite{Kou}. Kou also constructed a well-filtered non-sober dcpo.
Another example was given by Zhao, Xi and Chen \cite{ZXC}. Jia asked
whether every core-compact well-filtered $T_0$ space is sober
\cite[Question~2.5.19]{Jia}. Lawson, Wu and Xi \cite{LWX} and
Xu, Shen, Xi and Zhao \cite{XSSZ} gave affirmative answers.

Consider now the effect of local compactness alone on sobriety. An infinite set
endowed with the cofinite topology is locally compact but not sober. For the
Scott topology of a dcpo, Xu and Zhao posed the following question
\cite[Question~3.14]{XZ}.

{\bf If the Scott space of a dcpo $P$ is locally compact, must $\Sigma P$ be sober?}

A related question of Jia asks whether a core-compact meet-continuous
dcpo is Scott sober \cite[Question~4.5.8]{Jia}. This is also recorded
in \cite[Question~3.13]{XZ}. Jia proved sobriety for core-compact
join-complete dcpos \cite[Theorem~2.5.8]{Jia} and Miao, Yuan and Li
proved it for core-compact join-continuous dcpos \cite{MYL}. Xu and Ji
proved that every countable meet-continuous complete lattice is Scott
sober and they also showed that a core-compact meet-continuous dcpo is
Scott sober if each principal ideal is a complete lattice \cite{XJ1,XJ2}.
Under strong meet-continuity, Xie and Zhao showed that core-compactness
gives continuity \cite{XieZ}. Chen answered Jia's question by constructing
a meet-continuous dcpo whose Scott space is compact second countable
core-compact but not locally compact and non sober
\cite[Theorem~6.4]{Chen}.

For Question~3.14, He and Zhang proved Scott sobriety for locally compact
dcpos under either of two assumptions. In the first case the dcpo is
meet-continuous and coherent. In the second case its Scott topology is
second countable \cite[Theorems~3.2 and~4.13]{HZ}. He subsequently
proved the result for all locally compact meet-continuous dcpos
\cite[Theorem~5.17]{He}. Besides, He, Dong and Wang showed that a countable core-compact dcpo is
quasicontinuous \cite[Theorem~3.3]{HDW}. Recently, Chen, Kou and Yang proved
that on a countable dcpo, first countability of the Scott space is
equivalent to quasicontinuity \cite{CKY}. Since every locally compact
space is core-compact, a counterexample to Question~3.14 must have
uncountably many points.

In this paper we give a negative answer to Question~3.14 in ZFC.
In Sections~\ref{sec:construction} and~\ref{sec:results} we construct
a dcpo $P$ and determine a basis for $\sigma(P)$. The points are
assigned a rational height and an ordinal rank. A transfinite
construction of directed suprema also occurs in \cite[Sections~5--6]{Chen}.
Here, at each height $t$, a compact Hausdorff space parametrizes points
with prescribed strict upper sets. We prove that the map taking each
parameter to its point in $\Sigma P$ is continuous. The saturations of
suitable compact images give the compact neighbourhoods required for local compactness.
From the description of the Scott open sets we obtain a sequence of
distinct maximal elements converging to every point of $\Sigma P$.
Thus $\Sigma P$ is non-sober.

In Section~\ref{sec:criterion} we give a sufficient condition in terms of
countably generated upper sets. Let $A$ be a nonempty Scott closed subset
of a locally compact dcpo $L$. Given a nonempty $U\in\sigma(A)$, suppose
there is an at most countable set $S\subseteq U$ such that $\up_A S$
contains a nonempty open subset of $A$. Local compactness allows us to
replace $S$ by a finite subset with the same property. We use the
diagonal argument of \cite[Theorem~3.3]{HDW} and the argument with
finite sets of Keimel and Lawson \cite{KL}. When the condition holds
for all such $A$ and $U$, Theorem~\ref{thm:criterion} gives sobriety of
$\Sigma L$. 

\section{Preliminaries}\label{sec:pre}

\subsection{Order and topology}

We recall the notation concerning dcpos and their Scott spaces
\cite{CLD,GL}. Let $P$ be a poset. For $A\subseteq P$, put
$\up A=\{y\in P:(\exists x\in A)\ x\le y\}$ and
$\dn A=\{y\in P:(\exists x\in A)\ y\le x\}$. For a singleton $\{x\}$
we write $\up x$ and $\dn x$, respectively. A nonempty set $D\subseteq P$
is directed if for each $d_1,d_2\in D$ there exists $d\in D$ such that
$d_1,d_2\le d$. For $x\in D$, the set $D\cap\up x$ is directed and
cofinal in $D$. We call $P$ a dcpo if $\bigvee D$ exists for every
directed subset $D$ of $P$. For $a,b\in P$, write $a\ll b$ if
$b\le\bigvee D$ implies $D\cap\up a\ne\varnothing$ whenever $D$ is
directed and $\bigvee D$ exists. A dcpo is continuous if for every
$b\in P$, the set $\{a\in P:a\ll b\}$ is directed with supremum $b$.

A subset $U$ of a dcpo $P$ is Scott open if $U=\up U$ and for each directed subset $D$ of $P$,
$\bigvee D\in U$ implies $D\cap U\ne\varnothing$.
We denote the Scott topology by $\sigma(P)$, the Scott space by
$\Sigma P$, and the family of Scott closed subsets by $\Gamma(P)$.
A lower set is Scott closed if and only if it contains the supremum
of all its directed subsets. A dcpo $P$ is
meet-continuous if for every $x\in P$ and every directed $D\subseteq P$,
$x\le\bigvee D$ implies $x\in\cl_{\Sigma P}(\dn x\cap\dn D)$.

Let $X$ be a $T_0$ space. An irreducible closed set is a nonempty
closed set $A$ such that for all closed subsets $U,V\subseteq X$,
$A\subseteq U\cup V$ implies $A\subseteq U$ or $A\subseteq V$.
The space $X$ is sober if each irreducible closed set is of the form
$\cl_X\{x\}$ for a unique $x\in X$. A subset is saturated if it is the intersection of its
open neighbourhoods. We write $\OO(X)$ for the lattice of open sets and $K(X)$ for the
family of nonempty compact saturated subsets of $X$.  A topological space $X$ is
locally compact if for each $U\in\OO(X)$ and $x\in U$ there exist
$V\in\OO(X)$ and $K\in K(X)$ with $x\in V\subseteq K\subseteq U$.
It is core compact if $(\OO(X),\subseteq)$ is a continuous lattice.
We say that a topological space $X$ is coherent if the intersection of each pair of compact saturated sets is still compact. $X$ is well-filtered if for each filtered family
$\mathcal F\subseteq K(X)$  and each
$U\in\OO(X)$, $\bigcap\mathcal F\subseteq U$ implies $K\subseteq U$
for some $K\in\mathcal F$.

\subsection{Finite prefixes of compact sets}

Put $\N=\{1,2,\ldots\}$ and give $C=2^{\N}$ the product topology.
The Cantor space $C$ is a Baire space, so no nonempty open subset of $C$
can be covered by countably many nowhere dense subsets of $C$.
For $s\in\{0,1\}^k$, let $[s]=\{\xi\in C:\xi\!\upharpoonright k=s\}$,
where $\xi\!\upharpoonright k$ is the initial segment of $\xi$ of length $k$.
The family $\{[s]: k\in\N,\ s\in\{0,1\}^k\}$ is a basis for $C$.
For any set $J$, let $\Fin J$ be the set of its finite subsets. Given
$A\subseteq C$ and $k\in\N$, put
$\pi_k A=\{\xi\!\upharpoonright k:\xi\in A\}$. Since each length-$k$
cylinder is clopen, $\pi_k\overline A=\pi_k A$. For $\ell\ge k$ and
$B\subseteq\{0,1\}^{\ell}$, we likewise put
$\pi_k B=\{w\!\upharpoonright k:w\in B\}$.

Denote by $\KK$ the set of compact subsets of $C$, including
$\varnothing$. For $k\in\N$ and $B\subseteq\{0,1\}^k$, take
$\{L\in\KK:\pi_k L=B\}$ as a basic open set. Give each finite set
$2^{\{0,1\}^k}$ the discrete topology and put
\[
\mathcal S=\bigl\{(B_k)_{k\ge1}\in\prod_{k\ge1}2^{\{0,1\}^k}:
       \pi_k B_{k+1}=B_k\text{ for every }k\ge1\bigr\},
\]
where $\pi_k$ truncates each word to length $k$. Each compatibility
condition is clopen, so $\mathcal S$ is closed in the product.
The map $\Phi(L)=(\pi_k L)_{k\ge1}$ has inverse
\[
\Psi((B_k)_{k\ge1})=\bigcap_{k\ge1}\bigcup_{s\in B_k}[s].
\]
Indeed, compatibility extends every word in $B_k$ to an infinite
branch, and each compact $L\subseteq C$ is closed and determined by
its finite prefixes. The basic open sets of $\KK$ correspond under
$\Phi$ to single-coordinate cylinders in $\mathcal S$, which form a
basis there since the longest prefix determines all shorter prefixes.
Thus $\Phi$ is a homeomorphism and $\KK$ is compact and metrizable.
Finally, for $L,K\in\KK$,
$$
       L\subseteq K\quad\Longleftrightarrow\quad
       (\forall k\in\N)\ \pi_k L\subseteq\pi_k K.
$$
Consequently, for fixed $L\in\KK$, the set of all $K\in\KK$ containing
$L$ is closed in $\KK$.

\section{A dcpo with prescribed upper sets}\label{sec:construction}

Let $T=\Q\cap(0,1)$. We construct a poset $P$ and associate with each
$x\in P$ a height $h(x)\in T$ and an ordinal $\rho(x)$, the stage at
which $x$ is introduced. Whenever $x\le y$, the construction will give $h(x)\le h(y)$ and
$\rho(x)\ge\rho(y)$.
We first obtain an ordinal bound for the points in a prescribed upper set.

\subsection{Ordinal bounds from finite prefixes}

For each $L\in\KK$, let
$$
 \beta(L)=\limsup_{k\to\infty}k^{-1}\log_2\max\{1,|\pi_kL|\}.
$$
Denote by $\II$ the collection of all $A\subseteq C$ such that, for
each $\varepsilon>0$, there exists a sequence $(L_n)_{n\ge1}$ in $\KK$
with $A\subseteq\bigcup_{n\ge1}L_n$ and $\beta(L_n)<\varepsilon$
for all $n\ge1$.

Given a set $X$, a subfamily $\mathcal{I}\subseteq 2^{X}$ is called a $\sigma$-ideal if

(1) $\emptyset\in \mathcal{I}$;

(2) If $A\in\mathcal{I}$ and $B\subseteq A$, then $B\in\mathcal{I}$;

(3) If for each $n\in\mathbb{N}$, $A_{n}\in\mathcal{I}$, then $\bigcup\limits_{n\in\mathbb{N}}A_{n}\in\mathcal{I}$.

\begin{lemma}\label{lem:ideal}
There are an uncountable regular cardinal $\kappa$, an increasing family
$(G_\alpha)_{\alpha<\kappa}$ of members of $\II$, and a real number
$d>0$ such that no countable family of compact sets $L$ with
$\beta(L)<d$ covers $\bigcup_{\alpha<\kappa}G_\alpha$.
\end{lemma}
\begin{proof}
The defining covers show that $\II$ is hereditary and contains $\varnothing$
and all singletons. If $A_n\in\II$ for each $n$, then for any fixed
$\varepsilon>0$, the countable covers chosen for the sets $A_n$ together
form a countable cover of $\bigcup\limits_n A_n$ with the same bound on $\beta$.
Thus $\II$ is a $\sigma$-ideal.

$\mathbf{Claim\ 1:}$ $C\not\in\II$.

If $L\in\KK$ contains a cylinder $[s]$ of length $\ell$, then
$2^{k-\ell}\leq|\pi_k L|\leq 2^k$ for all $k\geq\ell$, whence $\beta(L)=1$.
Thus each $L\in\KK$ with $\beta(L)<1$ is closed with empty interior.
If $C\in\II$, the choice $\varepsilon=1$ gives a countable cover of $C$
by such nowhere dense sets, contradicting the Baire property.

Identify each cardinal with its initial ordinal and put
$\kappa=\min\{|\mathcal A|:\mathcal A\subseteq\II,\ \bigcup\mathcal A\notin\II\}$.

$\mathbf{Claim\ 2:}$ $\kappa$ is an uncountable regular cardinal.

This minimum exists. Indeed, the family of all singletons of $C$ consists
of members of $\mathcal I$ but its union is $C\notin\mathcal I$.
Moreover, $\kappa>\aleph_0$ since $\mathcal I$ is a $\sigma$-ideal. By the minimality of $\kappa$, the union of any family of fewer
than $\kappa$ members of $\mathcal I$ belongs to $\mathcal I$.

Choose a family $(A_\xi)_{\xi<\kappa}$ of members of $\mathcal I$ such that
$S=\bigcup\limits_{\xi<\kappa}A_\xi\notin\mathcal I$. For each $\alpha<\kappa$,
put
$$G_\alpha=\bigcup_{\xi\leq\alpha}A_\xi.$$
Since $|\alpha+1|<\kappa$, the minimality of $\kappa$ gives
$G_\alpha\in\mathcal I$. The family $(G_\alpha)_{\alpha<\kappa}$ is
increasing and its union is $S$.

Suppose that $\mu=\operatorname{cf}(\kappa)<\kappa$ and choose an increasing cofinal
sequence $(\alpha_i)_{i<\mu}$ in $\kappa$. For every $\alpha<\kappa$ there
is some $i<\mu$ with $\alpha\leq\alpha_i$, and hence
$G_\alpha\subseteq G_{\alpha_i}$. Consequently,
$$S=\bigcup_{\alpha<\kappa}G_\alpha
     =\bigcup_{i<\mu}G_{\alpha_i}.$$
The last union consists of fewer than $\kappa$ members of $\mathcal I$.
It therefore belongs to $\mathcal I$, a contradiction.
Thus $\operatorname{cf}(\kappa)=\kappa$.

Since $S\notin\II$, there exists $\varepsilon>0$ such that no countable
family of compact sets $L$ with $\beta(L)<\varepsilon$ covers $S$.
Choose $m_0\in\N$ with $\frac{1}{m_0}\leq\varepsilon$ and put $d=\frac{1}{m_0}$.
\end{proof}

Fix an injection $\nu:T\to\N$ and put $a=\frac{d}{4}$. For each $t\in T$, set
$e_t=\frac{d}{2^{\nu(t)+2}}$ and
$$
 p(t)=a+\sum_{q\in T,\,q>t}e_q,\ \ u(t)=p(t)+\frac{e_t}{2}.
$$
Since $\sum\limits_{q\in T} e_q\leq d\sum\limits_{n\ge1}\frac{1}{2^{n+2}}=\frac{d}{4}$ and $T$ has
no greatest element,
\[
 a<p(t)<u(t)\leq a+\sum_{q\in T}e_q-\frac{e_t}{2}<\frac{d}{2} .
\]
If $r,s\in T$ and $r<s$, then
$$
              p(r)-u(s)=\frac{e_s}{2}+\sum_{r<q<s}e_q>0 .
              \numid{eq:gap}
$$
Choose $M\in\N$ such that $(m+6)2^{\frac{am}{4}}\le 2^{am}$ for every
$m\ge M$. For $q\in T$ and $j,k\in\N$, we write
$m=m(q,j,k)=M+\nu(q)+j+k$. For each $\alpha<\kappa$ we may choose
a sequence $(\Gamma_{\alpha,j})_{j\ge1}$ in $\KK$ such that
$$
 G_\alpha\subseteq\bigcup_j\Gamma_{\alpha,j},\ \
 |\pi_k\Gamma_{\alpha,j}|\le 2^{\frac{a(M+j+k)}{4}}\quad(j,k\ge1).
 \numid{eq:sig}
$$
Since $G_\alpha\in\II$, there is a countable cover $(L_n)_{n\ge1}$
of $G_\alpha$ with $L_n\in\KK$ and $\beta(L_n)<\frac{a}{8}$. For each $n$, there exists a $k_{n}\in\mathbb{N}$ such that
$|\pi_kL_n|\le 2^{\frac{ak}{8}}$ for all $k_{n}\leq k$. Set $j_0=0$.
Inductively, choose $j_n>j_{n-1}$ and $k_{n}\leq\frac{aj_{n}}{4}$ such that for every $k<k_{n}$,
$$|\pi_kL_n|\leq 2^{k}\leq 2^{k_{n}}\leq 2^{\frac{aj_{n}}{4}}\le 2^{\frac{a(M+j_n+k)}{4}}.$$ Taking $\Gamma_{\alpha,j_n}=L_n$ for $n\ge1$ and
$\Gamma_{\alpha,j}=\varnothing$ at all other indices gives \eqref{eq:sig}.

For $t\in T$, put $I_t=\{(q,j)\in T\times\N:q>t\}$ and let
$$
 \GG_t=\{g\in\KK^{I_t}:
       |\pi_k g(q,j)|\le 2^{p(t)m(q,j,k)}
                  \text{ for }(q,j)\in I_t,\ k\in\N\}.
 \numid{eq:g}
$$
For fixed $(q,j)\in I_t$ and $k\ge1$, the inequality in \eqref{eq:g}
defines a finite union of clopen cylinders $\{g:\pi_k g(q,j)=B\}$,
indexed by the sets $B\subseteq\{0,1\}^k$ with $|B|\leq 2^{p(t)m(q,j,k)}$.
Intersecting over $(q,j)$ and $k$ gives a closed subset $\GG_t$ of
$\KK^{I_t}$. Since $I_t$ is countable and $\KK$ is compact metrizable,
$\GG_t$ is a compact metrizable space. For each $g\in\GG_t$, put
$$
\begin{aligned}
 U_t(g)&=\bigcup_{(q,j)\in I_t}g(q,j),\\
 B_t(g)&=\sup\bigl(\{0\}\cup\{\alpha<\kappa:G_\alpha\subseteq U_t(g)\}\bigr),
 & b_t(g)&=B_t(g)+1 .
\end{aligned}
$$
For $(q,j)\in I_t$, \eqref{eq:g} and $m(q,j,k)=M+\nu(q)+j+k$ give
\[
\beta(g(q,j))\leq\lim_{k\to\infty}\frac{p(t)m(q,j,k)}{k}=p(t)<d.
\]
Since $I_t$ is countable, by Lemma~\ref{lem:ideal},
$\bigcup\limits_{\beta<\kappa}G_\beta\not\subseteq U_t(g)$. As a consequence,
$$
 G_\alpha\subseteq U_t(g)\quad\Longrightarrow\quad
                   \alpha\le B_t(g)< b_t(g)<\kappa .
 \numid{eq:rank}
$$

\subsection{The transfinite construction}\label{sub:stages}

For $\alpha<\kappa$, let $S=P_{<\alpha}$ denote the union of the stages
strictly below $\alpha$. In particular $P_{<0}=\varnothing$. For each
$x$ introduced at stage $\alpha$, put $\rho(x)=\alpha$. If heights and
ordinals have been assigned to the elements of $D$, define
$$
 \Tr_D(q,j)=\overline{\bigcup_{\substack{y\in D\\h(y)=q}}
                       \Gamma_{\rho(y),j}}\quad\text{in }C .
$$
Thus $\Tr_D(q,j)=\varnothing$ whenever $D$ has no element of height $q$.
For every $x$ we shall verify the following estimate on its principal
upper set $\up x$.
$$
 |\pi_k\Tr_{\up x}(q,j)|\le 2^{u(h(x))m(q,j,k)}
                    \qquad(q\ge h(x),\ j,k\in\N).
 \numid{eq:invariant}
$$

At each stage $\alpha$ we make the following three constructions for
all data satisfying the indicated conditions. Each new point is indexed
by its stage, its construction, its defining data and its index within
that construction. At the same stage, new points corresponding
to different choices of data or to different constructions are incomparable.
All comparisons between new points for one choice of data are specified
below. An old point may lie above a new point. Each old point retains
its principal upper set. At stage $\alpha$ we use the induction
hypotheses that $h$ is monotone on $S$ and that \eqref{eq:invariant}
holds for every point of $S$. The verification of monotonicity for
the new comparisons is given in Lemma~\ref{lem:dcpo}.

\medskip\noindent\textbf{(I) Prescribed strict upper sets.}
Let $t\in T$ and $g\in\GG_t$ with $b_t(g)=\alpha$, and let $E$ be
an upper subset of $S$ such that
$$
  y\in E\quad\Longrightarrow\quad
     h(y)>t\ \text{ and }\
     \Gamma_{\rho(y),j}\subseteq g(h(y),j)\quad(j\in\N).
  \numid{eq:parameter}
$$
Adjoin a point $x=x(t,E,g)$ of height $t$ with $\up x=\{x\}\cup E$.
We call $x$ the \emph{parameter point} associated with $(t,E,g)$.
Then $\Tr_{\up x}(t,j)=\Gamma_{\alpha,j}$. For $q>t$, condition
\eqref{eq:parameter} and closedness of $g(q,j)$ give
$\Tr_{\up x}(q,j)\subseteq g(q,j)$. Hence \eqref{eq:invariant}
follows from \eqref{eq:sig} at $q=t$ and from \eqref{eq:g} at $q>t$.

\medskip\noindent\textbf{(II) Directed suprema at a fixed height.}
Let $z\in S$ with $h(z)=s$ and let $A$ be a set of
parameter points in $S$ of the same height with $z\notin A$. Put
$H=\up z\cup(\bigcup\limits_{y\in A}\up y)$ and $J=H\setminus\up z$.
Consider each pair $(z,A)$ for which $J$ is infinite and
$$
 \begin{aligned}
 &(\forall F\in\Fin J)(\exists y\in A)\quad F\cap\up y=\varnothing,\\
 &|\pi_k\Tr_H(q,j)|\le 2^{u(s)m(q,j,k)}
                               &&(q>s,\ j,k\in\N),\\
 &|\pi_k\Tr_H(s,j)|+2^{\frac{a m(s,j,k)}{4}}\le 2^{u(s)m(s,j,k)}
                               &&(j,k\in\N).
 \end{aligned}
 \numid{eq:blockcond}
$$
For each $K\subsetneq J$, adjoin a point $v_K$ of height $s$ and
write $v_J=z$. Order the new points by $v_K\le v_L$ if and only if
$K\subseteq L$. For $F\in\Fin J$ and $K\subseteq J$, put
$$
 S_F=\up z\cup
       \bigcup_{\substack{y\in A\\\up y\cap F=\varnothing}}\up y,
 \qquad
 H_K=\bigcap_{F\in\Fin K}S_F .
 \numid{eq:HK}
$$
For each $K\subsetneq J$, define the principal upper set of $v_K$ by
$$
          \up v_K=\{v_L:K\subseteq L\subsetneq J\}\cup H_K .
 \numid{eq:fullcone}
$$
If $F\subseteq F'$, then $S_{F'}\subseteq S_F$. It follows that
$H_F=S_F$ for finite $F\subseteq J$, $H_\varnothing=H$ and
$H_L\subseteq H_K$ for $K\subseteq L\subseteq J$. We also have
$H_J=\up z$. Indeed, $\up z\subseteq H_J\subseteq H$ and for any
$w\in J$, $w\notin S_{\{w\}}$. This verifies compatibility of
\eqref{eq:fullcone} with the definition $v_J=z$.

Let $K\subsetneq J$ and $j,k\in\mathbb N$.
Since $h(v_L)=s$, $\rho(v_L)=\alpha$ for every
$K\subseteq L\subsetneq J$ and $\Gamma_{\alpha,j}$ is closed in $C$, we have
\[
\operatorname{Tr}_{\uparrow v_K}(q,j)
=
\begin{cases}
\operatorname{Tr}_{H_K}(q,j), & q>s,\\[2pt]
\operatorname{Tr}_{H_K}(s,j)\cup\Gamma_{\alpha,j}, & q=s.
\end{cases}
\]
For $q>s$, the second inequality below follows from \eqref{eq:blockcond}
\[
\bigl|\pi_k\operatorname{Tr}_{\uparrow v_K}(q,j)\bigr|
\leq \bigl|\pi_k\operatorname{Tr}_{H}(q,j)\bigr|
\leq 2^{u(s)m(q,j,k)}.
\]
For $q=s$, \eqref{eq:sig} and $m(s,j,k)=M+\nu(s)+j+k$ give
\[
|\pi_k\Gamma_{\alpha,j}|
\leq 2^{a(M+j+k)/4}
\leq 2^{a m(s,j,k)/4}.
\]
Hence, by the last inequality in \eqref{eq:blockcond},
\[
\begin{aligned}
\bigl|\pi_k\operatorname{Tr}_{\uparrow v_K}(s,j)\bigr|
&\leq \bigl|\pi_k\operatorname{Tr}_{H_K}(s,j)\bigr|
     +|\pi_k\Gamma_{\alpha,j}|\\
&\leq \bigl|\pi_k\operatorname{Tr}_{H}(s,j)\bigr|
     +2^{a m(s,j,k)/4}\\
&\leq 2^{u(s)m(s,j,k)}.
\end{aligned}
\]
Since $h(v_K)=s$, this proves \eqref{eq:invariant} for $v_K$.

Let $\mathcal D$ be a nonempty directed subset of $\mathcal P(J)$ and put
$K_0=\bigcup\mathcal D$. We claim that
\begin{equation}\label{eq:union}
H_{K_0}=\bigcap_{K\in\mathcal D}H_K,\ \bigvee_{K\in\mathcal D}v_K=v_{K_0}.
\end{equation}

By directedness, every finite subset of $K_0$ is contained in some
$K\in\mathcal D$. Hence  $[K_0]^{<\omega}=\bigcup\limits_{K\in\mathcal D}[K]^{<\omega}$
and \eqref{eq:HK} gives
\[
H_{K_0}
=\bigcap_{F\in[K_0]^{<\omega}}S_F
=\bigcap_{K\in\mathcal D}\ \bigcap_{F\in[K]^{<\omega}}S_F
=\bigcap_{K\in\mathcal D}H_K.
\]

Since $v_J=z$ and $H_J=\uparrow z$, formula \eqref{eq:fullcone} holds also for $K=J$.
For every $K\subseteq J$, its two terms consist of new points and old
points, respectively. Thus
\[
\begin{aligned}
\bigcap_{K\in\mathcal D}\uparrow v_K
&=
\bigl\{v_L:L\subsetneq J,\
               K\subseteq L\text{ for every }K\in\mathcal D\bigr\}
\ \cup\!
\bigcap_{K\in\mathcal D}H_K\\
&=
\{v_L:K_0\subseteq L\subsetneq J\}\cup H_{K_0}\\
&=\uparrow v_{K_0}.
\end{aligned}
\]
Hence $v_{K_0}$ is the least upper bound of
$\{v_K:K\in\mathcal D\}$, as required.

Clearly, $\{v_F:F\in[J]^{<\omega}\}$ is directed. By \eqref{eq:union}, we know $\bigvee\limits_{F\in[J]^{<\omega}}v_F=v_J=z$.

Fix $F\in[J]^{<\omega}$. By the first condition in \eqref{eq:blockcond}, choose
$y\in A$ such that $\uparrow y\cap F=\varnothing$. By \eqref{eq:HK},
\[
y\in\uparrow y
\subseteq
\bigcup_{\substack{y'\in A\\ \uparrow y'\cap F=\varnothing}}
\uparrow y'
\subseteq S_F.
\]
Since $S_F\subseteq S_{F'}$ for every $F'\subseteq F$ and
$F\in[F]^{<\omega}$, it follows that
$S_F=\bigcap\limits_{F'\in[F]^{<\omega}}S_{F'}=H_F$.
Hence $y\in H_F\subseteq\uparrow v_F$ by \eqref{eq:fullcone}, so $v_F\leq y$.
We have proved
\begin{equation}\label{eq:closuretest}
\bigvee_{F\in[J]^{<\omega}}v_F=z\mbox{ and }(\forall F\in[J]^{<\omega},\exists y\in A, v_F\leq y).
\end{equation}

Subsequent stages preserve each $\uparrow v_F$, so the supremum
in \eqref{eq:closuretest} is also the supremum in $P$.
Let $B\in\Gamma(P)$ with $A\subseteq B$. Then we obtain $\{v_F:F\in[J]^{<\omega}\}\subseteq\downarrow A\subseteq B$. As $B$ is Scott closed, $z=\bigvee_{F\in[J]^{<\omega}}v_F\in B$.

\noindent\textbf{(III) Chains between distinct heights.}
Let $z\in S$ be any point and put $s=h(z)$. Let $(y_n)_{n\geq1}$ be
a sequence of parameter points in $S$, where $y_n=x(t_n,E_n,g_n)$,
$t_1<t_2<\cdots<s$, $\sup_{n\geq1}t_n=s$, and $E_n\subseteq\up z$
for every $n\geq1$.
Put $t_0=0$ and $r_\ell=\frac{t_{\ell-1}+t_\ell}{2}$. Adjoin a chain
$c_1<c_2<\cdots$ with $h(c_\ell)=r_\ell$ and $\rho(c_\ell)=\alpha$,
and put
\begin{equation}\label{eq:chain}
\uparrow c_\ell
=
\{c_v:v\geq\ell\}\cup\uparrow z\cup\{y_n:n\geq\ell\}.
\end{equation}
Since $\uparrow y_n=\{y_n\}\cup E_n$ and $E_n\subseteq\uparrow z$,
\[
(\uparrow c_\ell)\cap S
=
\uparrow z\cup\{y_n:n\geq\ell\}
=
\uparrow z\cup\bigcup_{n\geq\ell}\uparrow y_n.
\]
Thus $(\uparrow c_\ell)\cap S$ is upper in $S$. Moreover,
$\uparrow c_{\ell+1}\subseteq\uparrow c_\ell$ for every $\ell\geq 1$.

Fix $\ell,j,k\in\mathbb N$. For $q\geq s$, all $c_v$ and $y_n$
have height strictly below $q$, so
\[
\{w\in\uparrow c_\ell:h(w)=q\}
=
\{w\in\uparrow z:h(w)=q\}.
\]
Since $r_\ell<s$, \eqref{eq:gap} gives $u(s)<p(r_\ell)<u(r_\ell)$.
Applying \eqref{eq:invariant} to $z$, we obtain
\[
\bigl|\pi_k\operatorname{Tr}_{\uparrow c_\ell}(q,j)\bigr|
=
\bigl|\pi_k\operatorname{Tr}_{\uparrow z}(q,j)\bigr|
\leq 2^{u(s)m(q,j,k)}
\leq 2^{u(r_\ell)m(q,j,k)}.
\]

Now let $r_\ell\leq q<s$. Since $h(w)\geq s$ for $w\in\uparrow z$
and $r_\ell<t_\ell<r_{\ell+1}<t_{\ell+1}<\cdots<s$,
the definition of the trace gives
\[
\operatorname{Tr}_{\uparrow c_\ell}(q,j)
=
\begin{cases}
\Gamma_{\alpha,j},
   & q=r_v \text{ for some }v\geq\ell,\\
\Gamma_{\rho(y_n),j},
   & q=t_n \text{ for some }n\geq\ell,\\
\varnothing,
   & \text{otherwise}.
\end{cases}
\]
Indeed, each nonempty level contains a single point and each
$\Gamma_{\xi,j}$ is closed in $C$. By \eqref{eq:sig},
\[
\bigl|\pi_k\operatorname{Tr}_{\uparrow c_\ell}(q,j)\bigr|
\leq 2^{\frac{a(M+j+k)}{4}}
\leq 2^{u(r_\ell)m(q,j,k)},
\]
where $M+j+k\leq m(q,j,k)$ and $\frac{a}{4}<u(r_\ell)$.
This proves \eqref{eq:invariant} for $c_\ell$.

Finally, $\uparrow z\subseteq\uparrow c_\ell$ for every $\ell\geq 1$.
By \eqref{eq:chain},

$$\uparrow c_1\setminus\uparrow z=\{c_v:v\geq 1\}\cup\{y_v:v\geq 1\}\mbox{ and }c_v,y_v\notin\uparrow c_{v+1}\quad(v\geq 1).$$
It follows that
$\bigcap\limits_{\ell\geq 1}\uparrow c_\ell=\uparrow z\mbox{ and }\bigvee\limits_{\ell\geq 1}c_\ell=z$.

If $I\subseteq\mathbb N$ is unbounded, then for each $\ell\geq 1$
there is some $i\in I$ with $i\geq\ell$ and hence
$\uparrow c_i\subseteq\uparrow c_\ell$. Therefore, we know
\[
\bigcap_{i\in I}\uparrow c_i
=
\bigcap_{\ell\geq 1}\uparrow c_\ell
=\uparrow z,
\ \
\bigvee_{i\in I}c_i=z.
\]
\begin{lemma}\label{lem:dcpo}
The poset $P$ is a dcpo. Moreover, for every directed subset $D$ of $P$,
$$
h\Bigl(\bigvee D\Bigr)=\sup_{x\in D}h(x)
\quad\text{in }[0,1].
\numid{eq:height}
$$
\end{lemma}

\begin{proof}
At stage $\alpha<\kappa$, put $S=P_{<\alpha}$. The data and indices in
(I), (II) and (III) belong to
\[
\bigcup_{t\in T}\bigl(\{t\}\times\mathcal P(S)\times\mathcal G_t\bigr),
\ \ S\times\mathcal P(S)\times\mathcal P(S)
\mbox{ and } S\times S^{\N}\times\N,
\]
respectively.
Thus transfinite recursion gives the set
$P=\bigcup_{\alpha<\kappa}P_{<\alpha+1}$. We verify the order by induction on $\alpha$. For each new point $x$,
\[
\up x\cap S=
\begin{cases}
E, & x=x(t,E,g),\\
H_K, & x=v_K,\quad K\subsetneq J,\\
\displaystyle\up z\cup\bigcup_{n\geq\ell}\up y_n, & x=c_\ell .
\end{cases}
\]
Each set on the right is upper in $S$. By \eqref{eq:HK},
$H_L\subseteq H_K$ whenever $K\subseteq L$. By \eqref{eq:chain},
$\up c_m\cap S\subseteq\up c_\ell\cap S$ whenever $\ell\leq m$.
These inclusions give transitivity for comparisons involving old and
new points. Within each choice of data the order is equality in (I),
inclusion in (II), and the order of the indices in (III). Moreover,
\[
x\leq y\ \Longrightarrow\ \rho(y)\leq\rho(x)
\mbox{ and }
x\leq y\leq x\ \Longrightarrow\ \rho(x)=\rho(y).
\]
Comparable points of the same stage belong to the same construction
with the same data. Hence $x\leq y\leq x$ implies $x=y$ and $P$ is a
poset. By the induction hypothesis on $S$,
\[
\begin{aligned}
y\in E &\ \Longrightarrow\ h(x(t,E,g))=t<h(y),\\
y\in H_K\subseteq\up z\cup\bigcup_{w\in A}\up w
   &\ \Longrightarrow\ h(v_K)=s\leq h(y),\\
n\geq\ell &\ \Longrightarrow\ r_\ell\leq r_n<t_n<s.
\end{aligned}
\]
Thus $x\leq y$ implies $h(x)\leq h(y)$. Since
$\up_P y=\up_{P_{<\alpha+1}}y$ for $y\in P_{<\alpha+1}$, the suprema
computed in (II) and (III) are preserved in $P$.

Let $D\subseteq P$ be a directed subset. Choose $x\in D$ with
$\rho(x)=\min\rho[D]$. Then
\[
y\in D\cap\up x
\ \Longrightarrow\
\min\rho[D]\leq\rho(y)\leq\rho(x)=\min\rho[D].
\]
Hence every point of $D\cap\up x$ was introduced together with $x$
for the same choice of data. By directedness,
\[
\begin{aligned}
d\in D &\ \Longrightarrow\
  (\exists y\in D\cap\up x)\ d\leq y,\\
y_1,y_2\in D\cap\up x &\ \Longrightarrow\
  (\exists y\in D\cap\up x)\ (y_1\leq y,\ y_2\leq y).
\end{aligned}
\]
Thus $D\cap\up x$ is directed and cofinal in $D$, whence
$\bigcap\limits_{d\in D}\up d=\bigcap\limits_{y\in D\cap\up x}\up y$ and
$\sup_{d\in D}h(d)=\sup_{y\in D\cap\up x}h(y)$.

\noindent\textup{(I)} If $x=x(t,E,g)$, then $E\subseteq P_{<\rho(x)}$
and $\rho(x)=\min\rho[D]$, so $D\cap E=\varnothing$. Hence
\[
D\cap\up x=\{x\},\qquad \bigvee(D\cap\up x)=x,\qquad
\sup_{y\in D\cap\up x}h(y)=h(x).
\]

\noindent\textup{(II)} If $x$ was introduced in (II), put
\[
\mathcal D=\{K\subsetneq J:v_K\in D\cap\up x\}
\mbox{ and }K_0=\bigcup\mathcal D.
\]
Since $v_K\leq v_L$ if and only if $K\subseteq L$, $\mathcal D$ is
directed. By \eqref{eq:union},
\[
\bigvee(D\cap\up x)=\bigvee_{K\in\mathcal D}v_K=v_{K_0}\mbox{ and }
\sup_{y\in D\cap\up x}h(y)=s=h(v_{K_0}).
\]
This includes $K_0=J$, since $v_J=z$ and $h(z)=s$.

\noindent\textup{(III)} If $x$ was introduced in (III), put
$I=\{\ell\in\N:c_\ell\in D\cap\up x\}$. Then
$D\cap\up x=\{c_\ell:\ell\in I\}$ and $I\neq\varnothing$.
If $I$ is bounded, put $m=\max I$. Then
\[
\bigvee(D\cap\up x)=c_m\mbox{ and }
\sup_{\ell\in I}h(c_\ell)=r_m=h(c_m).
\]
If $I$ is unbounded, \eqref{eq:chain} gives
\[
\bigcap_{\ell\in I}\up c_\ell
=\bigcap_{\ell\geq1}\up c_\ell=\up z,
\mbox{ and }
\bigvee(D\cap\up x)=z.
\]
Since $t_{\ell-1}<r_\ell<t_\ell$ and $t_\ell\uparrow s$, unboundedness of $I$ gives
\[
\sup_{\ell\in I}h(c_\ell)=\sup_{\ell\in I}r_\ell=s=h(z).
\]

In each case, cofinality gives
$\bigvee D=\bigvee(D\cap\up x)$ and
\[h\Bigl(\bigvee D\Bigr)
=h\Bigl(\bigvee(D\cap\up x)\Bigr)
=\sup_{y\in D\cap\up x}h(y)
=\sup_{d\in D}h(d).
\]
Thus $P$ is a dcpo and \eqref{eq:height} holds.
\end{proof}

\begin{lemma}\label{lem:realize}
Let $t\in T$, $g\in\mathcal G_t$, and let $E$ be an upper subset of $P$
satisfying \eqref{eq:parameter}. There exists a unique parameter point
$x(t,E,g)$ associated with these data. Its strict upper set is $E$.
\end{lemma}

\begin{proof}
Put $\alpha=b_t(g)<\kappa$ and $S=P_{<\alpha}$. For each $y\in E$,
\eqref{eq:parameter} gives
\[
h(y)>t,\ \
\Gamma_{\rho(y),j}\subseteq g(h(y),j)
(j\in\mathbb N).
\]
Thus $(h(y),j)\in I_t$ for every $j\in\mathbb N$. By \eqref{eq:sig},
\[
G_{\rho(y)}
\subseteq \bigcup_{j\in\mathbb N}\Gamma_{\rho(y),j}
\subseteq \bigcup_{j\in\mathbb N}g(h(y),j)
\subseteq \bigcup_{(q,j)\in I_t}g(q,j)
=U_t(g).
\]
By \eqref{eq:rank},
$y\in E$ implies
$\rho(y)\leq B_t(g)<b_t(g)=\alpha$. Hence $E\subseteq S$. Since $E$ is upper in $P$ and $S$ carries the
induced order,
\[
\uparrow_S E=S\cap{\uparrow_P E}=S\cap E=E.
\]

At stage $\alpha$, construction \textup{(I)} therefore introduces
the point $x=x(t,E,g)$ with
\[
\rho(x)=\alpha,\  h(x)=t,\
\uparrow_{P_{<\alpha+1}}x=\{x\}\cup E.
\]
Any parameter point associated with $(t,E,g)$ must be introduced at
stage $b_t(g)=\alpha$, where \textup{(I)} introduces exactly one point
for this triple. Thus $x$ is unique.

Since $E\subseteq P_{<\alpha}$ and $\rho(x)=\alpha$, we have $x\notin E$.
Later stages preserve the principal upper set of $x$. Consequently, we konw
$$\{y\in P:x<y\}=(\uparrow_P x)\setminus\{x\}=(\uparrow_{P_{<\alpha+1}}x)\setminus\{x\}=(\{x\}\cup E)\setminus\{x\}=E.$$ The proof is complete.
\end{proof}

\section{Compact neighbourhoods and non-sobriety}\label{sec:results}

In this section, we determine a basis for $\sigma(P)$ and prove that
$\Sigma P$ is locally compact and non-sober.

For each $t\in T$, put
$$
 \HH_t=\{(E,g)\in 2^P\times\GG_t:E\text{ is an upper set of }P
                   \text{ and \eqref{eq:parameter} holds}\}.
$$
Here $2^P$ carries the product topology, with each $E\subseteq P$
identified with its characteristic function. By Lemma~\ref{lem:realize},
the mapping
$$
             i_t:\HH_t\longrightarrow P,\qquad
                  (E,g)\longmapsto x(t,E,g)
             \numid{eq:it}
$$
is well defined and injective. We write $\mathrm{pr}_2$ for the
second projection on $\HH_s$ when the height $s$ is fixed.

\begin{lemma}\label{lem:compact}
For each $t\in T$, $\mathcal H_t$ is a compact Hausdorff space.
Let $\mathcal A\subseteq\mathcal H_s$,
$v\in\operatorname{cl}_{\mathcal H_s}\mathcal A\setminus\mathcal A$,
$z=i_s(v)$ and $A=i_s[\mathcal A]$. Suppose that $\rho[A\cup\{z\}]$
is bounded in $\kappa$ and that $H=\uparrow z\cup\bigcup_{y\in A}\uparrow y$
satisfies the two inequalities in \eqref{eq:blockcond}. Then
$z\in\operatorname{cl}_{\Sigma P}A$.
\end{lemma}

\begin{proof}
Fix $t\in T$. For $K,L\in\mathcal K$,
\[
K\subseteq L
\quad\Longleftrightarrow\quad
(\forall k\geq1)\ \pi_k K\subseteq\pi_k L.
\]
Hence, taking all sets of pairs $(E,g)$ in $2^P\times\mathcal G_t$,
\[
\begin{aligned}
(2^P\times\mathcal G_t)\setminus\mathcal H_t
={}&\bigcup_{y\leq w}\{(E,g):y\in E,\ w\notin E\}\\
&{}\cup\bigcup_{h(y)\leq t}\{(E,g):y\in E\}\\
&{}\cup\bigcup_{\substack{h(y)>t\\ j,k\geq1}}
  \{(E,g):y\in E,\
       \pi_k\Gamma_{\rho(y),j}\not\subseteq\pi_k g(h(y),j)\}.
\end{aligned}
\]
The coordinate conditions on $E$ are clopen. For $h(y)>t$, the map
$g\mapsto\pi_k g(h(y),j)$ is continuous into the finite discrete space
$2^{\{0,1\}^k}$. Thus each set in the three unions is clopen.
Hence $\mathcal H_t$ is closed in the compact Hausdorff space
$2^P\times\mathcal G_t$.

Write $v=(E_0,g_0)$. For $F\in[P\setminus\uparrow z]^{<\omega}$, put
\[
V_F=
\bigl\{(E,g)\in\mathcal H_s:E\cap F=\varnothing\bigr\}
\setminus i_s^{-1}[F].
\]
The condition $E\cap F=\varnothing$ is a finite intersection of
clopen coordinate conditions. Since $i_s$ is injective,
$|i_s^{-1}[F]|\leq |F|<\infty$. Hence $i_s^{-1}[F]$ is closed
in $\mathcal H_s$, and $V_F$ is open. Since $\uparrow z=\{z\}\cup E_0$, we have
\[
 F\cap\up z=\varnothing
 \quad\Longrightarrow\quad F\cap E_0=\varnothing\ \text{and}\ i_s(v)=z\notin F
 \quad\Longrightarrow\quad v\in V_F.
\]

As $v\in\operatorname{cl}_{\mathcal H_s}\mathcal A$, choose
$(E,g)\in V_F\cap\mathcal A$ and put $y=i_s(E,g)$. Then
\[
y\in A\setminus F,\ E\cap F=\varnothing\mbox{ and }
\uparrow y\cap F=(\{y\}\cup E)\cap F=\varnothing.
\]

Since finite subsets of $\mathcal H_s$ are closed and
$v\in\operatorname{cl}_{\mathcal H_s}\mathcal A\setminus\mathcal A$,
the set $\mathcal A$ is infinite. By injectivity of $i_s$, $A$ is
infinite and $z\notin A$. For $y\in A$, we have $h(y)=s=h(z)$.
If $y\in\uparrow z$, then $y\in E_0$. So \eqref{eq:parameter} gives
$h(y)>s$. Put $J=H\setminus\uparrow z$. We deduce that
$$A\subseteq J,\ |J|\geq\aleph_0\mbox{ and }
(\forall F\in[J]^{<\omega},\exists y\in A,
F\cap\uparrow y=\varnothing).
$$

Put $\alpha=\sup\rho[A\cup\{z\}]+1$. By boundedness and since
$\kappa$ is a limit ordinal, $\alpha<\kappa$. Hence
$A\cup\{z\}\subseteq P_{<\alpha}$ and further
$\uparrow_{P_{<\alpha}}w=\uparrow_P w$ for
$w\in A\cup\{z\}$.

Thus $H$ and $J$ have the same values in $P_{<\alpha}$ and in $P$.
The two inequalities in \eqref{eq:blockcond} hold by hypothesis.
Construction \textup{(II)} at stage $\alpha$ therefore gives, by
\eqref{eq:closuretest}, a directed family satisfying
\[
\bigvee_{F\in[J]^{<\omega}}v_F=z,\]
and for every $F\in[J]^{<\omega}$ there exists $y\in A$ with $v_F\leq y$.
If $B\in\Gamma(P)$ contains $A$, then lowerness gives
$\{v_F:F\in[J]^{<\omega}\}\subseteq B$. As $B$ is Scott closed,
$z=\bigvee_{F\in[J]^{<\omega}}v_F\in B$. Consequently,
$z\in\bigcap\{B\in\Gamma(P):A\subseteq B\}
=\operatorname{cl}_{\Sigma P}A$.
\end{proof}
\begin{proposition}\label{prop:cont}
For each $s\in T$, the mapping $i_s:\HH_s\to\Sigma P$ is continuous.
\end{proposition}

\begin{proof}
Fix $s\in T$. Let $B\in\Gamma(P)$ and put $D=i_s^{-1}[B]$.

\smallskip\noindent\textbf{Claim 1.}
For every $g\in\GG_s$, the set
$D_g=D\cap\mathrm{pr}_2^{-1}\{g\}$ is compact.

Let $v\in\cl_{\HH_s}D_g$. By continuity of $\mathrm{pr}_2$, $\mathrm{pr}_2(v)\in\cl_{\GG_s}\{g\}=\{g\}$.

Suppose $v\notin D_g$. Put $z=i_s(v)$, $A=i_s[D_g]$ and
$H=\up z\cup\bigcup_{y\in A}\up y$. Then
$\rho[A\cup\{z\}]=\{b_s(g)\}$ and further
$\{w\in H:h(w)=s\}=A\cup\{z\}$. For $q>s$ and $w\in H$ with $h(w)=q$, \eqref{eq:parameter} gives
$\Gamma_{\rho(w),j}\subseteq g(q,j)$. Since $g(q,j)$ is closed,
\eqref{eq:g} gives
\[
\Tr_H(q,j)\subseteq g(q,j)\mbox{ and }
|\pi_k\Tr_H(q,j)|
\leq |\pi_k g(q,j)|
\leq 2^{p(s)m}
\leq 2^{u(s)m}
\]
for $m=m(q,j,k)$.
At $q=s$, we have $\Tr_H(s,j)=\Gamma_{b_s(g),j}$.
For $m=m(s,j,k)$, \eqref{eq:sig} and the choice of $M$ give
\[
|\pi_k\Tr_H(s,j)|+2^{\frac{am}{4}}
\leq 2\cdot 2^{\frac{am}{4}}
\leq 2^{am}
\leq 2^{u(s)m}.
\]
By Lemma~\ref{lem:compact}, this yields $i_s(v)=z\in\cl_{\Sigma P}A\subseteq B$.

Thus $v\in D\cap\mathrm{pr}_2^{-1}\{g\}=D_g$, a contradiction.
Hence $D_g$ is closed in the compact space $\HH_s$, proving Claim~1.

Fix $v\in\HH_s\setminus D$ and put $g=\mathrm{pr}_2(v)$.
By Claim~1 and regularity of the compact Hausdorff space $\HH_s$,
choose an open set $O\subseteq\HH_s$ such that $D_g\subseteq O$ and $v\notin\overline O$.

\smallskip\noindent\textbf{Claim 2.}
There exists an open neighbourhood $V$ of $g$ in $\GG_s$ such that
\begin{equation}\label{eq:tube}
D\cap\mathrm{pr}_2^{-1}(V)\subseteq O.
\end{equation}

Assume that such $V$ does not exist. Take a decreasing countable neighbourhood base
$(V_n)_{n\geq1}$ at $g$ in the metrizable space $\GG_s$ and choose
\[
v_n=(E_n,g_n)\in(D\setminus O)\cap\mathrm{pr}_2^{-1}(V_n).
\]
Then $g_n\to g$. Put $y_n=i_s(v_n)$ and $\alpha_n=b_s(g_n)$.
By compact metrizability of $\KK^{\N}$, pass to a subsequence such that
\[
(\Gamma_{\alpha_n,j})_{j\geq1}\longrightarrow(L_j)_{j\geq1}
\quad\text{in }\KK^{\N}.
\]
The finite discrete prefix coordinates stabilize along this subsequence.
At index $r$, require $\pi_k g_n(q,j)=\pi_k g(q,j)$ whenever
$q>s$ and $m(q,j,k)\le r$, and $\pi_k\Gamma_{\alpha_n,j}=\pi_k L_j$
whenever $m(s,j,k)\le r$. There are only finitely many such requirements
since $m(q,j,k)=M+\nu(q)+j+k$ and $\nu$ is injective. Choose the
$r$th subsequence index larger than its predecessor and beyond the
stabilization indices for all these requirements. Relabelling, we obtain
\begin{equation}\label{eq:thin}
\begin{aligned}
\pi_k g_n(q,j)&=\pi_k g(q,j)
   &&(q>s,\ n\geq m(q,j,k)),\\
\pi_k\Gamma_{\alpha_n,j}&=\pi_k L_j
   &&(n\geq m(s,j,k)).
\end{aligned}
\end{equation}

Since $p(s)<u(s)$, choose $m_0$ such that
$m+1\leq 2^{(u(s)-p(s))m}$ for all $m\geq m_0$, and fix $N\geq m_0$.
For $q>s$ put $m=m(q,j,k)$. By \eqref{eq:thin},
\[
\pi_k\!\left(g(q,j)\cup\bigcup_{n\geq N}g_n(q,j)\right)
=\pi_k g(q,j)\cup\bigcup_{N\leq n<m}\pi_k g_n(q,j).
\]
If $m<m_0$, the last union is empty and \eqref{eq:g} bounds the
cardinality by $2^{p(s)m}\leq 2^{u(s)m}$. If $m\geq m_0$, the
cardinality is at most $(m+1)2^{p(s)m}\leq 2^{u(s)m}$.
Thus in both cases,
\begin{equation}\label{eq:unionbounds}
\left|\pi_k\!\left(g(q,j)\cup\bigcup_{n\geq N}g_n(q,j)\right)\right|
\leq 2^{u(s)m(q,j,k)}
\qquad(q>s,\ j,k\geq1).
\end{equation}

The closures of the tails form a decreasing family of nonempty closed
subsets of the compact space $\HH_s$. Choose
\[
v'\in\bigcap_{\ell\geq N}\cl_{\HH_s}\{v_n:n\geq\ell\}.
\]
Since $v_n\notin O$ and $g_n\to g$, we obtain
\[
v'\in\HH_s\setminus O\mbox{ and }
\mathrm{pr}_2(v')\in
\bigcap_{\ell\geq N}\cl_{\GG_s}\{g_n:n\geq\ell\}=\{g\}.
\]
It follows from $D_g\subseteq O$ that $v'\notin D$. Put
\[
\mathcal A=\{v_n:n\geq N\},\
z=i_s(v')\mbox{ and }
H=\up z\cup\bigcup_{n\geq N}\up y_n.
\]
Then $v'\in\cl_{\HH_s}\mathcal A\setminus\mathcal A$ and
\[
\sup\rho[i_s[\mathcal A]\cup\{z\}]
=\sup\bigl(\{b_s(g)\}\cup\{\alpha_n:n\geq N\}\bigr)<\kappa
\]
because $\operatorname{cf}(\kappa)>\aleph_0$.

For $q>s$, it follows from \eqref{eq:parameter} and
$\pi_k\overline L=\pi_k L$ for $L\subseteq C$ that
\[
\pi_k\Tr_H(q,j)
\subseteq
\pi_k\!\left(g(q,j)\cup\bigcup_{n\geq N}g_n(q,j)\right).
\]
Thus \eqref{eq:unionbounds} gives the first inequality in
\eqref{eq:blockcond}. For $q=s$, put $m=m(s,j,k)$. Since the points
of $H$ of height $s$ are precisely $z$ and the $y_n$ with $n\geq N$, we have
\[
\begin{aligned}
\pi_k\Tr_H(s,j)
&=\pi_k\Gamma_{b_s(g),j}
  \cup\bigcup_{n\geq N}\pi_k\Gamma_{\alpha_n,j}\\
&\subseteq
  \pi_k\Gamma_{b_s(g),j}\cup\pi_k L_j
  \cup\bigcup_{N\leq n<m}\pi_k\Gamma_{\alpha_n,j}.
\end{aligned}
\]
The inclusion follows from \eqref{eq:thin}. By \eqref{eq:sig}, each
set on the right has at most $2^{\frac{am}{4}}$ elements, including $\pi_k L_j$
by \eqref{eq:thin}. There are at most $2+(m-1)=m+1$ such sets. Hence
\[
|\pi_k\Tr_H(s,j)|+2^{\frac{am}{4}}
\leq(m+2)2^{\frac{am}{4}}
\leq 2^{am}
\leq 2^{u(s)m}.
\]
By Lemma~\ref{lem:compact}, $i_s(v')=z\in\cl_{\Sigma P}i_s[\mathcal A]\subseteq B$.

Thus $v'\in D$, contrary to the choice of $v'$. This proves Claim~2.

By \eqref{eq:tube}, $\mathrm{pr}_2^{-1}(V)\setminus\overline O$
is an open neighbourhood of $v$ disjoint from $D$. So $D$ is
closed in $\HH_s$ and hence $i_s:\HH_s\to\Sigma P$ is continuous.
\end{proof}

\begin{theorem}\label{thm:local}
$\Sigma P$ is locally compact. A basis for $\sigma(P)$
is $\{W(t,F):t\in T,\ F\in[P]^{<\omega}\}$, where
\begin{equation}\label{eq:basis}
W(t,F)=\{y\in P:h(y)>t\}\setminus\bigcup_{w\in F}\dn w.
\end{equation}
\end{theorem}

\begin{proof}
The set $\{y\in P:h(y)>t\}$ is upper by monotonicity of $h$. For every
directed $D\subseteq P$, \eqref{eq:height} gives
\[
h\Bigl(\bigvee D\Bigr)>t
\quad\Longleftrightarrow\quad
\sup_{d\in D}h(d)>t
\quad\Longleftrightarrow\quad
(\exists d\in D)\ h(d)>t.
\]
So $\{y\in P:h(y)>t\}\in\sigma(P)$. Since $\dn w$ is Scott closed
for each $w\in P$ and $F$ is finite, $W(t,F)\in\sigma(P)$.

Fix $z\in U\in\sigma(P)$ and put $s=h(z)$. We claim that there exists
$t\in T$ with $t<s$ such that
\begin{equation}\label{eq:lower}
(E,g)\in\HH_t,\ E\subseteq\up z
\Longrightarrow i_t(E,g)\in U.
\end{equation}
Assume that such $t$ does not exist. Taking $t_n=\frac{ns}{n+1}\in T$, we have
$t_n<t_{n+1}<s$ and $\sup\limits_{n\geq1}t_n=s$. For each $n$, choose
\[
(E_n,g_n)\in\HH_{t_n},\
E_n\subseteq\up z\mbox{ and }
y_n=i_{t_n}(E_n,g_n)\notin U.
\]
Since $\operatorname{cf}(\kappa)>\aleph_0$, $\alpha=\sup\bigl(\{\rho(z)\}\cup\{\rho(y_n):n\geq1\}\bigr)+1<\kappa$. Thus $z,y_n\in P_{<\alpha}$ for all $n$ and their principal upper
sets already have their final values. The construction \textup{(III)} at
stage $\alpha$ gives
\[
c_1<c_2<\cdots,\
\bigvee_{\ell\geq1}c_\ell=z\mbox{ and }
c_\ell\leq y_\ell\quad(\ell\geq1).
\]
Since $z\in U$ and $U$ is Scott open, $c_\ell\in U$ for some $\ell$.
Then $y_\ell\in U$ as $U$ is upper, a contradiction.

Fix $t$ satisfying \eqref{eq:lower}. By Lemma~\ref{lem:compact} and
Proposition~\ref{prop:cont}, $D=\HH_t\setminus i_t^{-1}[U]$ is compact.
By \eqref{eq:lower}, $(E,g)\in D$ implies $E\setminus\up z\neq\varnothing$. The sets $\{(E,g)\in\HH_t:w\in E\}$ are clopen. Hence there exists
$F\in[P\setminus\up z]^{<\omega}$ such that
\[
D\subseteq\bigcup_{w\in F}\{(E,g)\in\HH_t:w\in E\}.
\]
If $D=\varnothing$, take $F=\varnothing$. Put
\[
A_F=i_t\bigl[\{(E,g)\in\HH_t:E\cap F=\varnothing\}\bigr].
\]
The set $\{(E,g)\in\HH_t:E\cap F=\varnothing\}$ is clopen in $\HH_t$ and disjoint from $D$.
Consequently $A_F$ is compact and $A_F\subseteq U$. Moreover, $h(z)=s>t$ and $F\cap\up z=\varnothing$ imply $z\in W(t,F)$.

Let $y\in W(t,F)$. Set
\[
E=\up y,\qquad g(q,j)=\Tr_{\up y}(q,j)\quad ((q,j)\in I_t).
\]
Each $g(q,j)$ is closed in $C$ and hence belongs to $\KK$. If
$t<q<h(y)$, then $\{w\in\up y:h(w)=q\}=\varnothing$. So
$g(q,j)=\varnothing$. If $q\geq h(y)$, put $m=m(q,j,k)$. Since
$t<h(y)$, \eqref{eq:gap} and \eqref{eq:invariant} give
\[
|\pi_k g(q,j)|
=|\pi_k\Tr_{\up y}(q,j)|
\leq 2^{u(h(y))m}<2^{p(t)m}.
\]
Thus $g\in\GG_t$. For each $w\in E$ and $j\geq1$,
\[
h(w)\geq h(y)>t\mbox{ and }
\Gamma_{\rho(w),j}
\subseteq
\overline{\bigcup_{\substack{w'\in\up y\\ h(w')=h(w)}}
                    \Gamma_{\rho(w'),j}}
=g(h(w),j).
\]
Hence $(E,g)\in\HH_t$. Since $y\in W(t,F)$, we have
$E\cap F=\up y\cap F=\varnothing$. Whence $x(t,E,g)\in A_F$.
By Lemma~\ref{lem:realize}, the strict upper set of $x(t,E,g)$ is
$E=\up y$. Thus $x(t,E,g)<y$ and $y\in\up A_F$. Since $U$ is upper,
\begin{equation}\label{eq:sandwich}
z\in W(t,F)\subseteq\up A_F\subseteq U.
\end{equation}
Thus, $\Sigma P$ is locally compact and $\{W(t,F):t\in T,\ F\in[P]^{<\omega}\}$ is a basis for $\sigma(P)$.
\end{proof}

\begin{theorem}\label{thm:main}
$\Sigma P$ is not sober.
\end{theorem}

\begin{proof}
For each $n\geq1$, put
\[
b_n=1-\frac{1}{n+1}\in T\mbox{ and }
m_n=x(b_n,\varnothing,0),
\]
where $0(q,j)=\varnothing$ for all $(q,j)\in I_{b_n}$.
Then $0\in\GG_{b_n}$ and \eqref{eq:parameter} holds for
$E=\varnothing$. By Lemma~\ref{lem:realize},
$h(m_n)=b_n, \up m_n=\{m_n\}$. Thus each $m_n$ is maximal and $m_n\neq m_k$ whenever $n\neq k$. Let $t\in T$ and $F\in[P]^{<\omega}$. Since
$m_n$ is maximal, \eqref{eq:basis} gives
\[
\begin{aligned}
m_n\notin W(t,F)
&\quad\Longleftrightarrow\quad
b_n\leq t\ \text{or}\ (\exists w\in F)\ m_n\leq w\\
&\quad\Longleftrightarrow\quad
n\leq\frac{t}{1-t}\ \text{or}\ m_n\in F.
\end{aligned}
\]
As $t<1$ and the $m_n$ are distinct,
\[
\left|\{n\geq1:m_n\notin W(t,F)\}\right|
\leq \left\lfloor\frac{t}{1-t}\right\rfloor+|F|<\infty.
\]
By Theorem~\ref{thm:local}, every nonempty $U\in\sigma(P)$ contains
some $W(t,F)$. Consequently, for each nonempty Scott open subset $U\in\sigma(P)$, there exists $N\geq1$ such that $\forall n\geq N,\ m_n\in U$. In particular, $m_n\to p$ in $\Sigma P$ for every $p\in P$ and
$\operatorname{cl}_{\Sigma P}\{m_n:n\geq1\}=P$.

Let $U,V\in\sigma(P)$ be nonempty. Choose $N_U,N_V$ such that
$m_n\in U$ for $n\geq N_U$ and $m_n\in V$ for $n\geq N_V$. Then
$m_{\max\{N_U,N_V\}}\in U\cap V$. Hence $P$ is an irreducible Scott
closed set. As $m_{n}$ is maximal in $P$ for each $n$, $P$ does not exist a largest element.
Thus $\Sigma P$ is not sober.
\end{proof}

\begin{proposition}\label{cor:boundaries}
$\Sigma P$ is not first countable.
\end{proposition}

\begin{proof}
Fix $s\in T$ and put $Y_s=\{x(s,\varnothing,g):g\in\GG_s\}$.
By Lemma~\ref{lem:realize}, for each $y=x(s,\varnothing,g)\in Y_s$,
$h(y)=s, \up y=\{y\}$.
Fix $(q,j)\in I_s$. For each $\xi\in C$ and $(r,i)\in I_s$, define
\[
g_\xi(r,i)=
\begin{cases}
\{\xi\}, & (r,i)=(q,j),\\
\varnothing, & (r,i)\neq(q,j),
\end{cases}
\]
For all $(r,i)\in I_s$ and $k\geq1$,
$|\pi_k g_\xi(r,i)|\leq1\leq 2^{p(s)m(r,i,k)}$. Hence $g_\xi\in\GG_s$ by \eqref{eq:g}. By injectivity of $i_s$,
if $\xi\neq\eta$, then $g_\xi\neq g_\eta$ and further $x(s,\varnothing,g_\xi)\neq x(s,\varnothing,g_\eta)$. Thus $|Y_s|\geq |C|=2^{\aleph_0}$.

For $y\in Y_s$ and $w\in P$, maximality gives
$y\in\dn w$ if and only if $y=w$. Hence, by \eqref{eq:basis},
\[
Y_s\cap W(t,F)=
\begin{cases}
Y_s\setminus F, & t<s,\\
\varnothing, & t\geq s.
\end{cases}
\]
Conversely, for every $F\in[Y_s]^{<\omega}$, $Y_s\setminus F=Y_s\cap W(\frac{s}{2},F)$.
By Theorem~\ref{thm:local}, the relative
topology on $Y_s$ is therefore
\[
\{U\cap Y_s:U\in\sigma(P)\}
=\{\varnothing\}\cup\{Y_s\setminus F:F\in[Y_s]^{<\omega}\}.
\]

Fix $y\in Y_s$. Suppose $(V_n)_{n\geq1}$ is a countable open
neighbourhood basis at $y$ in $Y_s$. Each $Y_s\setminus V_n$ is finite,
so
\[
\left|\{y\}\cup\bigcup_{n\geq1}(Y_s\setminus V_n)\right|
\leq\aleph_0<|Y_s|.
\]
Choose $y'\in\bigl(\bigcap_{n\geq1}V_n\bigr)\setminus\{y\}$.
Then $Y_s\setminus\{y'\}$ is an open neighbourhood of $y$ in $Y_s$.
However,  if $y'\in V_n$, then $V_n\not\subseteq Y_s\setminus\{y'\}$. This is a contradiction. A countable neighbourhood basis
$(U_n)_{n\geq1}$ at $y$ in $\Sigma P$ would induce the countable
neighbourhood basis $(U_n\cap Y_s)_{n\geq1}$ at $y$ in $Y_s$.
Hence $\Sigma P$ is not first countable.
\end{proof}
It follows from \cite[Theorem~5.17]{He} that $P$
is not meet-continuous. This gives the following question.

\begin{problem}\label{prob:first-countable-local}
Let $L$ be a dcpo such that $\Sigma L$ is first countable and locally compact. Is $\Sigma L$ sober?
\end{problem}

\section{A sufficient condition for Scott sobriety}\label{sec:criterion}

Let $L$ be a dcpo and let $A$ be a Scott closed subset of $L$. For
$S\subseteq A$, put $\up_A S=A\cap\up_L S$. Every directed subset of $A$
has the same supremum in $A$ and $L$. Hence every Scott closed subset of
$A$ is Scott closed in $L$, and $\sigma(A)=\{A\cap U:U\in\sigma(L)\}$.
If $\Sigma L$ is locally compact and $x\in A\cap U$ with $U\in\sigma(L)$,
choose a compact saturated $K$ with $x\in\operatorname{int}_L K\subseteq K\subseteq U$.
Then $A\cap K$ is closed in $K$ and saturated in $A$, and
$x\in A\cap\operatorname{int}_L K\subseteq A\cap K\subseteq A\cap U$.
Thus $\Sigma A$ is locally compact.

\subsection{Countably generated upper sets}

The following lemma uses the diagonal construction in the proof of
\cite[Theorem~3.3]{HDW}. Here only the set of generators is assumed to
be countable.

\begin{lemma}\label{lem:finitepart}
Let $L$ be a dcpo. Suppose $S\subseteq L$ is at most countable and $K$
is compact in $\Sigma L$. If $K\subseteq\operatorname{int}_L(\up_L S)$,
then there is a finite subset $E$ of $S$ such that $K\subseteq\up_L E$.
\end{lemma}
\begin{proof}
If $K=\varnothing$, take $E=\varnothing$. If $S$ is finite, take $E=S$.
Suppose that $K\ne\varnothing$ and write $S=\{s_1,s_2,\ldots\}$. Put
$V=\operatorname{int}_L(\up_L S)$. Assume that
$K\nsubseteq\up_L\{s_1,\ldots,s_n\}$ for each $n\ge1$. Choose
$a_n\in K\setminus\up_L\{s_1,\ldots,s_n\}$ and set
$$
 C_k=(L\setminus V)\cup\bigcup_{n\ge k}\dn_L a_n
 \qquad(k\ge1).
$$

We first show that $C_k$ is Scott closed in $L$. It is a lower set.
Let $D\subseteq C_k$ be directed. If $\bigvee D\notin V$, then
$\bigvee D\in C_k$. Suppose $\bigvee D\in V$. Since $V$ is Scott open
and $V\subseteq\up_L S$, there exist $d_0\in D\cap V$ and $j\ge1$
with $s_j\le d_0$. For each $d\in D\cap\up_L d_0$ we have
$d\in V\cap C_k$, and hence $d\le a_n$ for some $n\ge k$. The
inequalities $s_j\le d_0\le d\le a_n$ imply $n<j$ by the choice
of $a_n$. Thus
$$
 D\cap\up_L d_0\subseteq\bigcup_{k\le n<j}\dn_L a_n .
$$
The set $D\cap\up_L d_0$ is directed and cofinal in $D$. Since the
finite union on the right is Scott closed, it contains $\bigvee D$.
Hence $\bigvee D\in C_k$.

We next show that $\bigcap_{k\ge1} C_k=L\setminus V$. The inclusion
$L\setminus V\subseteq\bigcap_{k\ge1} C_k$ follows from the definition.
For $v\in V$, choose $j\ge1$ with $s_j\le v$. If $n\ge j$, then
$s_j\nleq a_n$, so $v\nleq a_n$. It follows that $v\notin C_j$. Now
the Scott open sets $L\setminus C_k$ increase with $k$ and cover
$V\supseteq K$. By compactness there is a $k\ge1$ with
$K\subseteq L\setminus C_k$, contrary to $a_k\in K\cap C_k$.
\end{proof}

\begin{theorem}\label{thm:criterion}
Let $L$ be a dcpo such that $\Sigma L$ is locally compact. Suppose that
for every nonempty Scott closed subset $A$ of $L$ and every nonempty
$U\in\sigma(A)$, there exists an at most countable subset $S$ of $U$
satisfying
$$
 \operatorname{int}_A(\up_A S)\ne\varnothing .
 \numid{eq:criterion}
$$
Then $\Sigma L$ is sober.
\end{theorem}
\begin{proof}
Let $A$ be an irreducible Scott closed subset of $L$. We prove that
$A=\dn_L p$ for some $p\in A$.

\smallskip\noindent\textbf{Claim 1.} For each nonempty $U\in\sigma(A)$
there exists a finite set $E$ such that
$$
 E\subseteq U,\qquad
 \varnothing\ne\operatorname{int}_A(\up_A E)\subseteq\up_A E\subseteq U .
 \numid{eq:finitepiece}
$$
By hypothesis, there exists an at most countable set $S\subseteq U$
satisfying \eqref{eq:criterion}. Take
$x\in\operatorname{int}_A(\up_A S)$. By local compactness of $\Sigma A$,
there exists $K\in K(\Sigma A)$ with
$$
 x\in\operatorname{int}_A K\subseteq K
       \subseteq\operatorname{int}_A(\up_A S).
$$
Applying Lemma~\ref{lem:finitepart} to $K$ in the dcpo $A$, we obtain a
finite $E\subseteq S$ such that $K\subseteq\up_A E$. Hence
$x\in\operatorname{int}_A(\up_A E)$. As $U$ is upper in $A$, we also
have $\up_A E\subseteq U$. This proves Claim~1.

\smallskip\noindent\textbf{Claim 2.} There is a directed subset $D$ of
$A$ which is dense in $\Sigma A$.

Put
$$
 \mathcal E=\{E\subseteq A:E\text{ is finite and }
                   \operatorname{int}_A(\up_A E)\ne\varnothing\}.
$$
By Claim~1, $\mathcal E$ is nonempty. Let $E_1,E_2\in\mathcal E$.
It follows from the irreducibility of $A$ that
$$
 V=\operatorname{int}_A(\up_A E_1)\cap
          \operatorname{int}_A(\up_A E_2)\ne\varnothing .
$$
By Claim~1 again, there is an $E_3\in\mathcal E$ with $E_3\subseteq V$.
Then $\up_A E_3\subseteq\up_A E_1\cap\up_A E_2$. Thus $\mathcal E$
is directed with respect to the Smyth preorder
$E\preceq H\iff\up_A H\subseteq\up_A E$. By Rudin's lemma
\cite[Corollary~3.5]{HK}, there exists a directed subset $D$ of
$\bigcup\mathcal E$ such that $D\cap E\ne\varnothing$ for every
$E\in\mathcal E$. Given a nonempty $U\in\sigma(A)$, choose
$E\in\mathcal E$ with $E\subseteq U$ by \eqref{eq:finitepiece}.
Then $D\cap U\ne\varnothing$, proving Claim~2.

Take $D$ as in Claim~2 and put $p=\bigvee_L D$. Since $A$ is Scott
closed, $p\in A$. The principal ideal $\dn_L p$ is Scott closed in $L$
and contains $D$. Thus
$$
          A=\cl_{\Sigma L}D\subseteq\dn_L p\subseteq A .
$$
Consequently $A=\dn_L p=\cl_{\Sigma L}\{p\}$, as required.
\end{proof}

If $L$ is countable, each nonempty $U\in\sigma(A)$ satisfies
\eqref{eq:criterion} with $S=U$. For a fixed irreducible Scott closed
set $A$, the proof also gives the following consequence.

\begin{corollary}\label{cor:obstruction}
Let $L$ be a dcpo such that $\Sigma L$ is locally compact. If an
irreducible Scott closed subset $A$ of $L$ has no generic point, then
there exists a nonempty $U\in\sigma(A)$ such that
$$
 (\forall S\subseteq U)\quad |S|\le\aleph_0
       \ \Longrightarrow\ \operatorname{int}_A(\up_A S)=\varnothing .
$$
\end{corollary}
\begin{proof}
Otherwise, every nonempty $U\in\sigma(A)$ would contain an at most
countable set $S$ satisfying \eqref{eq:criterion}. Applying Claims~1
and~2 in the proof of Theorem~\ref{thm:criterion} to $A$, we would
obtain $p\in A$ with $A=\dn_L p$, a contradiction.
\end{proof}

\subsection{The condition in the counterexample}

Let $P$ be the dcpo constructed in Section~\ref{sec:construction}. By
Theorem~\ref{thm:main}, $P$ is an irreducible Scott closed set without
a largest element. We show that for $A=P$ the conclusion of
Corollary~\ref{cor:obstruction} holds for every nonempty $U\in\sigma(P)$.

\begin{proposition}\label{prop:rankinterior}
For each nonempty $U\in\sigma(P)$ and each $\alpha<\kappa$, there exists
a maximal element $z$ of $P$ such that $z\in U$ and $\rho(z)>\alpha$.
Consequently,
$$
 \operatorname{int}_P(\up_P S)=\varnothing
 \qquad(S\subseteq P,\ |S|\le\aleph_0).
 \numid{eq:emptyinterior}
$$
\end{proposition}
\begin{proof}
Choose a basic open set $W(t,F)\subseteq U$ as in \eqref{eq:basis}.
Let $\beta=\max(\{\alpha\}\cup\rho[F])$ and take $u,q_0\in T$ with
$t<u<q_0$. For each $(q,j)\in I_u$, define
$$
 g(q,j)=
 \begin{cases}
   \Gamma_{\beta,j}, & q=q_0,\\
   \varnothing, & q\ne q_0 .
 \end{cases}
$$
For $q=q_0$, \eqref{eq:sig} gives
$|\pi_k\Gamma_{\beta,j}|\le 2^{\frac{a(M+j+k)}{4}}\le 2^{p(u)m(q_0,j,k)}$.
Hence $g\in\GG_u$. Since
$G_\beta\subseteq\bigcup_j\Gamma_{\beta,j}\subseteq U_u(g)$,
we have $b_u(g)>\beta$ by \eqref{eq:rank}. By
Lemma~\ref{lem:realize} the point $z=x(u,\varnothing,g)$ exists and
$\up_P z=\{z\}$. Thus $z$ is maximal, $h(z)=u>t$ and
$\rho(z)=b_u(g)>\beta$. In particular $z\notin F$. If $z\le w$ for
some $w\in F$, then $z=w$ by maximality. It follows that
$z\in W(t,F)\subseteq U$ and $\rho(z)>\alpha$.

To prove \eqref{eq:emptyinterior}, let $S$ be a nonempty at most
countable subset of $P$. Since $\kappa$ is uncountable and regular,
$\gamma=\sup\rho[S]<\kappa$. For $y\in\up_P S$ choose $x\in S$ with
$x\le y$. Then $\rho(y)\le\rho(x)\le\gamma$, so
$$
   \up_P S\subseteq\{y\in P:\rho(y)\le\gamma\}.
$$
The first assertion shows that every nonempty Scott open subset of $P$
contains a point outside this last set. Hence $\up_P S$ has empty
interior. The assertion for $S=\varnothing$ is immediate.
\end{proof}

\vspace{0.2cm}
{\bf AI Declaration:} Generative AI was used for language editing and to assist in expanding and checking parts of the mathematical proofs. The authors are responsible for the mathematical content.

\end{document}